\documentclass[12pt]{article}
\usepackage[utf8]{inputenc}
\usepackage[a4paper, margin=2.5cm]{geometry}
\usepackage{amsmath,amsthm,amssymb,enumerate,enumitem,graphicx,makeidx,authblk,mathtools,tikz}
\usepackage{indentfirst}
\usepackage{todonotes}
\usepackage{multicol}
\usepackage{xcolor}
\usepackage[
pdftex, 
colorlinks=true, 
citecolor=blue,
hyperindex, 
plainpages=false, 
pagebackref=true, 
bookmarksopen, 
bookmarksnumbered
]{hyperref}

\usepackage{caption}
\usepackage{subcaption}
\usepackage{placeins}
\usepackage{algorithm}
\usepackage{algpseudocode}
\usetikzlibrary{arrows.meta,decorations.markings}
\usetikzlibrary{shapes.geometric}
\newtheorem{theorem}{Theorem}

\newtheorem{lemma}[theorem]{Lemma}
\newtheorem{corollary}[theorem]{Corollary}
\newtheorem{proposition}[theorem]{Proposition}
\newtheorem*{claim*}{Claim}

\numberwithin{equation}{section}
\numberwithin{theorem}{section}

\newcommand{\R}{\mathbb{R}}
\newcommand{\C}{\mathbb{C}}
\newcommand{\N}{\mathbb{N}}
\newcommand{\Z}{\mathbb{Z}}

\renewcommand{\Re}{\mathrm{Re }}

\makeindex

\title{Infinitely Many Periodic Solutions
for a Price Model with Two Delays}

\author[1]{Istv\'an Bal\'azs}
\affil[1]{HUN-REN--SZTE Analysis and Applications Research Group, Bolyai Institute, University of Szeged, Aradi v\'ertan\'uk tere 1, Szeged, H-6720, Hungary}
\author[2]{{Thuy Thi Hoang}}
\affil[2]{Bolyai Institute, University of Szeged, Aradi v\'ertan\'uk tere 1, Szeged, H-6720, Hungary}
\author[1]{{Tibor Krisztin}}

\date{\today}

\begin{document}
	
	\maketitle	
	
	\begin{abstract}  
We study the  delay differential equation   
$x'(t) = a [x(t) - x(t - 1)] - g(x(t - \tau)) $ 
where $a>0$, $\tau>0$, $g\colon \mathbb{R}\ni u\mapsto u |u|^\kappa\in\mathbb{R}$ with $\kappa>0$, which 
 is a modification of the Brunovský--Erdélyi--Walther price model by incorporating a reaction delay $\tau>0$. 
The main result is that, for every $a>0$, $\tau>0$, $\kappa>0$, there exists a sequence of 
periodic solutions whose minimal periods tend to zero, and amplitudes tend to infinity. 
The proof combines three ingredients: the hyperbolicity of a Kaplan--Yorke type periodic orbit, the persistence of periodic solutions under perturbations of Poincar\'e maps, and an arithmetic property of the delays. 
	\end{abstract}
	
	
	\begin{subject}
{34K13, 34K27}
\end{subject}

	\setcounter{footnote}{0}

\section{Introduction}
\label{sec:intro}

The existence, multiplicity, and stability of periodic solutions are central questions in the theory of delay differential equations. Even scalar equations with a single delay may exhibit complicated oscillatory behavior, and the presence of several delays introduces additional difficulties. In particular, the coexistence of infinitely many periodic orbits for a fixed equation is a phenomenon of considerable interest.

Several examples of delay differential equations admitting infinitely many periodic orbits are known. Nussbaum~\cite{Nussbaum1979} constructed nonlinearities for which a scalar equation with delayed negative feedback possesses infinitely many periodic solutions. Subsequently, Vas~\cite{Vas2011} proved that, for every $\mu>0$, there exists a smooth function $f\colon \mathbb R\to\mathbb R$, satisfying $xf(x)>0$ for $x\ne0$, such that the equation
\begin{equation*}
x'(t)=-\mu x(t)-f(x(t-1))
\end{equation*}
has infinitely many slowly oscillating periodic solutions so that the corresponding periodic orbits are hyperbolic and stable. The construction is based on a suitable choice of the feedback function and a sequence of contracting return maps. 

Fiedler et al.~\cite{Fiedler2020} used a different mechanism for the Duffing delay equation 
\begin{equation*}
x''(t)+a x(t)+b x(t-T)+x^3(t)=0.
\end{equation*}
They established the coexistence of infinitely many large-amplitude periodic solutions whose minimal periods tend to zero, and investigated their stability. Their construction exploits the symmetry of periodic solutions of the corresponding Hamiltonian ordinary differential equation. For suitable periods, the delayed term can be replaced by an instantaneous term along these solutions, leading to an exact reduction to an ordinary differential equation.

In the present paper, we investigate the scalar delay differential equation
\begin{equation}\label{eq:main}
x'(t)=a[x(t)-x(t-1)]-g(x(t-\tau)),
\tag{$E$}
\end{equation}
where $a>0$, $\tau>0$, $\kappa>0$, and $g:\mathbb{R}\ni\xi\mapsto \xi|\xi|^\kappa\in\mathbb{R}$.
The motivation for studying equation \eqref{eq:main} comes from the works of Brunovsk\'y, Erd\'elyi, and Walther \cite{BEW,Erd} on the differential equation
\begin{equation}\label{eq:price}
 x'(t)=a[x(t)-x(t-1)]-|x(t)|x(t)
\end{equation}
with $a>0$. Equation \eqref{eq:price} was introduced as a model for the evolution of the price of an asset. The term $a[x(t)-x(t-1)]$ represents a positive response to the recent tendency of the price, whereas the nonlinear term $-|x(t)|x(t)$ describes negative feedback to deviations from equilibrium. The interaction of these two effects can give rise to oscillatory behavior. 
The zero solution $x=0$ of \eqref{eq:price} is not hyperbolic; nevertheless, it is globally asymptotically stable if $a\in(0,1)$ \cite{BK}. 
For $a>1$, $x=0$ is unstable, and slowly oscillating periodic solutions exist with minimal periods tending to infinity as $a\to 1^+$ \cite{Walther-1,Walther-2}.   
State-dependent delay \cite{Stumpf} and distributed delay \cite{GKK} 
version of  \eqref{eq:price} were studied as well. 

The introduction of the second delay $\tau$ in \eqref{eq:main} represents a time delay arising from information dissemination, agent reaction times, and trade execution; the nonlinear $g$ 
allows more general feedback than $-x|x|$. 
The paper \cite{HK} constructed $1/n$-periodic periodic solutions of equation \eqref{eq:main} for all $a>0$ and delays of the form 
$\tau=\tau_{k,n}=(4k+1)/(4n)$ with $n\in\N$ and $k\in\N_0$. 
All periodic solutions, found in \cite{HK} by using the homogeneity of $g$, were rescaled versions of the 
unique (up to time-translation) Kaplan--Yorke type 4-periodic solution $Q:\mathbb{R}\to\mathbb{R}$ of the 
equation
\begin{equation}\label{eq:g1}
x'(t)=-g(x(t-1)). 
\tag{$E_{g,1}$}
\end{equation}
\cite{HK} showed that, although global attractivity of $x=0$ fails to hold 
in case $a\in (0,1)$ and $\tau=\tau_{k,n}$, the region of attractivity 
of $x=0$ tends to the whole phase space $C([-1,0],\R)$ as $\tau\to 0^+$. 

This paper aims to prove that, for every choice of the positive parameters, 
equation \eqref{eq:main} has infinitely many distinct periodic orbits.

\medskip

\begin{theorem}\label{mainresult}
For every $a>0$, $\tau>0$, and $\kappa>0$, equation \eqref{eq:main} possesses a sequence of nonconstant periodic solutions $x_j$ with minimal periods $T_j$ and amplitudes $A_j$ such that $T_j\to0$ and $A_j\to\infty$ as $j\to\infty$. In particular, \eqref{eq:main} has infinitely many distinct periodic orbits.
\end{theorem}

\medskip

Although this conclusion resembles the result of Fiedler et al. \cite{Fiedler2020}, our approach is different. We consider a first-order scalar equation with a fixed homogeneous nonlinearity and two delays. The periodic solutions are constructed by rescaling and perturbing a hyperbolic periodic orbit of an auxiliary delay differential equation. Unlike the construction in~\cite{Fiedler2020}, an exact reduction to an ordinary differential equation is not available in general. Furthermore, in contrast to~\cite{Vas2011}, the nonlinearity is prescribed rather than specially designed to produce infinitely many periodic orbits.

The proof of Theorem \ref{mainresult} combines three ingredients: the hyperbolicity of a Kaplan--Yorke periodic orbit, the persistence of periodic solutions under perturbations of Poincar\'e maps, and an arithmetic property of the delays. 
We briefly describe the main steps of the proof. 

Our first result demonstrates that 
the Kaplan--Yorke type 4-periodic solution $Q:\mathbb{R}\to\mathbb{R}$ of 
equation \eqref{eq:g1} is hyperbolic with one simple Floquet multiplier $\lambda_*>1$ outside the unit circle. 
We follow the technique of  Chow and Walther \cite{ChowWalther1988} with 
 modifications since their condition fails to hold 
here. 
 On the one hand, here the homogeneity of $g$ makes 
some estimations easier than in \cite{ChowWalther1988}. On the other hand,  \cite{ChowWalther1988} assumes 
that $g'$ decreases on $(0,\infty)$, while our $g'$ increases on $(0,\infty)$, 
and consequently \cite{ChowWalther1988} obtains stability, and we obtain instability of the periodic orbit. 

Using the homogeneity of $g$, it follows that, for every $\sigma>0$, 
$Q^\sigma(t)=\sigma^{-1/\kappa}Q(t/\sigma)$ is a  $4\sigma$-periodic solution of 
\begin{equation}\label{eq:gsigma}
x'(t)=-g(x(t-\sigma)).
\tag{$E_{g,\sigma}$}
\end{equation}
For $\sigma\in (0,1)$, the hyperbolicity of $Q^\sigma$ 
follows from the hyperbolicity of $Q$. 

For given positive parameters $ a,\tau,\kappa$,  
we look for a periodic solution $x$ of \eqref{eq:main} with minimal period of the form 
$T=T_{k,\sigma}=\tfrac{\tau}{k+\sigma}$ for some $k\in\N_0$ and $\sigma\in (0,1)$. 
The $T$-periodic $x:\R\to\R$ is a solution of \eqref{eq:main} if and only if 
$u:\R\ni t\mapsto T^{1/\kappa}x(Tt)\in\R$ is a $1$-periodic $C^1$ function satisfying
\begin{equation}\label{eq:u-1}
u'(t)=aT_{k,\sigma}\left[u(t)-u\left(t-1/{T_{k,\sigma}}\right)\right]-g(u(t-\sigma-k)).
\end{equation}
Using the $1$-periodicity of $u$, $u$ also satisfies 
\begin{equation}\label{eq:u-2}
u'(t)=aT_{k,\sigma}\left[u(t)-u\left(t-\left\{ 1/ {T_{k,\sigma}}\right\}\right)\right]-g(u(t-\sigma)),
\end{equation}
where $\{\cdot\}$ denotes the fractional part. 
Aiming to find parameters $k\in\N_0$ and $\sigma\in (0,1)$ such that equation 
 \eqref{eq:u-2} has a $1$-periodic solution $u$, 
we fix a 
$\sigma_0\in (\frac{1}{4},\frac{1}{3})$ and rescale the solution $u$ of  \eqref{eq:u-2} by 
$v:\R \ni t\mapsto\left(\frac{\sigma}{\sigma_0}\right)^{1/\kappa}u\left(\frac{\sigma}{\sigma_0}t\right)\in\R.$
Then $v$ is $\frac{\sigma_0}{\sigma}$-periodic and satisfies the equation 
\begin{equation}\label{eq:aux}
v'(t)=\alpha_{k,\sigma}\left[v(t)-v\left(t-\rho_{k,\sigma}\right)\right]-g(v(t-\sigma_0)),
\end{equation}
where 
$\alpha_{k,\sigma}=\frac{a\tau\sigma}{\sigma_0(k+\sigma)}$, 
    $\rho_{k,\sigma}=\frac{\sigma_0}{\sigma}\left\{\frac{k+\sigma}{\tau}\right\}$. 
We study the auxiliary equation \eqref{eq:aux} with parameters $k\in\N_0$ and $\sigma\in (0,1)$. 
If $k\in\N_0$ and $\sigma\in (0,1)$ are found so that equation \eqref{eq:aux} has a $\frac{\sigma_0}{\sigma}$-periodic 
solution $v$, then $x(t)=\left(\frac{\sigma_0}{\sigma T}\right)^{1/\kappa}v\left(\frac{\sigma_0}{\sigma T}t\right)\in\R$ is a $T$-periodic solution 
of \eqref{eq:main}
 with $T=T_{k,\sigma}=\tfrac{\tau}{k+\sigma}$. 
A crucial fact is that, for all large $k\in\N$, the coefficient $\alpha_{k,\sigma}$ is small 
uniformly in $\sigma\in (0,1)$, and thus \eqref{eq:aux} can be considered as a small perturbation of $v'(t)=-g(v(t-\sigma_0))$ for which $Q^{\sigma_0}$ is a hyperbolic $4\sigma_0$-periodic solution. 
Then a result of Lani-Wayda \cite{LaniWayda} on the persistence of hyperbolic periodic orbits under small perturbations can be used. 
However, the application of this standard approach requires nontrivial arguments.  
As $k\in\N_0$ and $\sigma\in (0,1)$ vary,  
we need to control the delay $\rho_{k,\sigma}$ in \eqref{eq:aux}.  
Using an elementary number-theoretic argument, 
 for every $\tau\ne \frac{1}{4n}$, $n\in\N$, there exist a $\delta$-neighborhood 
 $I_{1/4,\delta}=[\frac{1}{4}-\delta,\frac{1}{4}+\delta]$ of $\frac{1}{4}$ 
 and a sequence 
 $(k_j)_{j=1}^\infty$ in $\N$ such that $k_j\to\infty$ as $j\to\infty$, and, for each fixed $j\in\N$, the delay function 
 $I_{1/4,\delta}\ni\sigma\mapsto \rho_{k_j,\sigma}\in \R$ 
is continuous and its range is in $(0,1)$.
Then, by the persistence result of \cite{LaniWayda}, there exists a $j_0\in\N$ 
such that for all $j\ge j_0$ equation \eqref{eq:aux}, with $k=k_j$ and $\sigma\in I_{1/4,\delta}$, 
has a hyperbolic periodic solution $v^{j,\sigma}$ with minimal period 
$\omega_{j,\sigma}$. 
To guarantee the desired equality $\omega_{j,\sigma}=\frac{\sigma_0}{\sigma}$ for some $\sigma\in I_{1/4,\delta}$, we need the continuity of
$I_{1/4,\delta} \ni\sigma\mapsto \omega_{j,\sigma}\in (0,\infty)$, 
and that 
$\omega_{j,\sigma}\to 4\sigma_0$ as $j\to\infty$ uniformly in $\sigma\in 
I_{1/4,\delta}$. 
The continuity of $\sigma\mapsto \omega_{j,\sigma}$ does not immediately follow from the persistence result \cite{LaniWayda}. 
The reason is that the parameter $\sigma\in I_{1/4,\delta}$ appears in the delay of the 
term $x(t-\rho_{k_j,\sigma})$. 
Although $\sigma\mapsto \rho_{k_j,\sigma}$ is $C^1$ smooth, 
the map $C\times I_{1/4,\delta}\ni (\phi,\sigma)\mapsto \phi (-\rho_{k_j,\sigma})\in\R$ 
is not $C^1$ smooth because of the lack of smoothness of the evaluation map $C\times (-1,0)\ni (\phi,s)\mapsto \phi(s)\in\R$.   
We therefore work directly with the periodic solutions. 
The uniqueness of the periodic orbits for each fixed parameter value $\sigma$ 
plays a key role in the proof. 
These facts combined yield, for all sufficiently large $j\in\N$,  a $\sigma\in I_{1/4,\delta}$ with $\omega_{j,\sigma}=\frac{\sigma_0}{\sigma}$. 
 
The case $\tau=\frac{1}{4n}$ for some $n\in\N$, is much simpler; the search for $1$-periodic solutions of equation \eqref{eq:u-2} reduces to 
 $u'(t)=-g(u(t-1/4))$, for which infinitely many Kaplan--Yorke type solutions 
 exist by \cite{HK}. 
 
The paper is organized as follows. 
In Section 2, in addition to the notation and definitions, we recall a result of Mallet-Paret and Sell 
\cite{MalletParetSell} on the connection between the moduli of Floquet multipliers and the value of a discrete 
Lyapunov functional on generalized eigenspaces. A corollary of this result is an important step toward hyperbolicity of periodic orbits. A simplified form of the persistence result of Lani-Wayda \cite{LaniWayda} is presented here as well. 
Section 3 contains the proof of the hyperbolicity of the periodic solution $Q^\sigma$ for $\sigma\in (0,1]$. 
Based on the hyperbolicity results, Section 4 completes the proof of Theorem \ref{mainresult}. 
Finally, Section 5 contains a discussion.

\section{Preliminaries}
\label{sec:preli}

Let $\mathbb{R}$, $\Z$, $\mathbb{N}$, $\mathbb{N}_0$ and $\mathbb{C}$ denote the set of reals, integers, positive integers, nonnegative integers and 
 complex numbers, respectively. 

Let $C=C([-1,0],\mathbb R)$ and $C_\C=C([-1,0],\mathbb C)$ be equipped with the norm 
$\|\phi\|=\max_{-1\le\theta\le0}|\phi(\theta)|$. 
For an interval $I$ with $t,t-1\in I$, and a continuous 
function $u\colon I\to\R$ or $u\colon I\to \C$, we write $u_t\in C$ or $u_t\in C_\C$, where 
$u_t(\theta)=u(t+\theta)$, $-1\le\theta\le0$.  

For Banach spaces $X,Y$, let
$\mathcal L(X,Y)$ denote the space of bounded linear operators from
$X$ to $Y$.
Whenever $A$ is a bounded linear operator on a real Banach space, its spectrum will mean the spectrum of its complexification $A_{\mathbb C}$.

For an open $\mathcal{U}\subset C$ let $F\colon \mathcal{U}\to \R$ be a $C^1$-smooth function. 
Consider the delay differential equation 
\begin{equation}\label{eq:F}
    x'(t)=F(x_t). 
\end{equation}
For a given $\phi\in \mathcal{U}$, there is a unique non-continuable solution $x^\phi\colon [-1,t_\phi)\to\R$
 with $0<t_\phi\le \infty$, that is, 
$x^\phi$ is continuous on $[-1,t_\phi)$, $x_0^\phi=\phi$, $x^\phi$ is differentiable 
on $(0,t_\phi)$, and satisfies equation \eqref{eq:F} for all $t\in (0,t_\phi)$; 
moreover, any other solution is a restriction of $x^\phi$ to an interval 
$[-1,T)$ with some $T\in (1,t_\phi)$. 

Suppose that $p\colon \R\to\R$ is a periodic solution of \eqref{eq:F} with minimal period $\omega>0$. 
The linear variational equation of \eqref{eq:F} along $p$ is the equation 
\begin{equation}\label{eq:linvarF}
    y'(t)=L(t)y_t
\end{equation}
where $L(t)=DF(p_t)\in \mathcal{L}(C,\mathbb{R})$, $L(t+\omega)=L(t)$ for all $t\in\R$. 
All functions $\phi\in C_\C$ define unique solutions $y^\phi\colon [-1,\infty)\to\C $ of \eqref{eq:linvarF}, that is, 
continuous functions with $y^\phi_0=\phi$, which are differentiable on $(0,\infty)$ 
satisfying \eqref{eq:linvarF}. If $\phi\in C$ then $y^\phi(t)\in R$ for all $t\ge -1$. 
The period-$\omega $ map $M\colon C\ni\phi\mapsto y_\omega^\phi\in C$ and its extension $M_\C\colon C_\C\to C_\C$, 
$M_\C(\phi+i\psi)=M(\phi)+iM(\psi)$, $\phi,\psi\in C$, are called monodromy operators. 
For $n\omega\ge 1$, by the Arzel\`a--Ascoli theorem, $M^n$ and $M^n_\C$ are compact operators. 
The Floquet spectrum $\sigma(M_\C)\setminus\{0\}$ consists entirely of point spectrum
(Floquet multipliers), of which there are at most countably many, and each is isolated and of
finite multiplicity. 
Each Floquet multiplier $\lambda$ admits a nontrivial solution $y\colon \R\to\C$ of \eqref{eq:linvarF} with 
$y(t+\omega)=\lambda y(t)$ for all $t\in\R$. 
As $p'(t)$ is a nontrivial $\omega$-periodic solution of  \eqref{eq:linvarF}, $\lambda=1$ is a Floquet multiplier. 

For any $\lambda\in \C\setminus\{0\}$, denote 
$$
G_\lambda =\bigcup_{m=1}^\infty \ker (M_\C-\lambda I)^m
$$
 the generalized eigenspace for $M_\C$, which is a finite-dimensional subspace of $C_\C$
(and is just $\{0\}$ for all but countably many $\lambda$). 
Define for any $\rho>0$ 
$$
\mathcal{G}_\rho=\Re \left( \bigoplus_{|\lambda|=\rho}G_\lambda\right), \quad 
\mathcal{H}_\rho=\Re \left( \bigoplus_{|\lambda|\ge\rho}G_\lambda\right),
$$
which are the real parts of the spans of the generalized eigenspaces of eigenvalues with absolute values 
as indicated, and which are both finite-dimensional. 

The periodic solution $p$ of \eqref{eq:F} is called hyperbolic if $1$ is a Floquet multiplier with 
one-dimensional generalized eigenspace and if there is no other Floquet multipliers belonging to the unit circle in $\C$. 

Equation \eqref{eq:g1} is a particular case of \eqref{eq:F}. 
In \cite{HK}, applying the Kaplan--Yorke method \cite{KY}, we proved the existence of a 4-periodic solution 
$Q\colon \R\to\R$ of \eqref{eq:g1} with special symmetry $Q(t+2)=-Q(t)$, $t\in\R$, and amplitude
$$
A=\left(\frac{1}{\kappa+2}
\int_0^1 \left[s(1-s)\right]^{-\frac{\kappa+1}{\kappa+2}}\, ds
\right)^{1/\kappa}.
$$
Uniqueness of $Q$ is guaranteed by fixing 
$  Q(-1)=Q(1)=0$ and  $Q(0)=A>0$. In this case  $Q$ strictly increases on $(-1,0)$, and it strictly decreases on
$(0,1)$.  

The linear variational equation of \eqref{eq:g1} along $Q$ is 
\begin{equation}\label{eq:linvarg}
    y'(t)=b(t)y(t-1)
\end{equation}
 with $b(t)=-g'(Q(t-1))=-(\kappa +1)|Q(t-1)|^\kappa$, $t\in\R$. 
Note that $b(t+2)=b(t)$, $t\in\R$, and 
$b(t)<0$ for all $t\in\R\setminus 2\Z$. 
Let $M_Q\colon C_\C\ni\phi\mapsto y_4^\phi \in C_\C$ denote the monodromy operator. 
Clearly, $Q'$ is a nontrivial solution of \eqref{eq:linvarg}, and 1 is an 
eigenvalue of $M_Q$ with eigenfunction $Q'_0$. 

 The Floquet multipliers of \eqref{eq:linvarg} were studied in \cite{ChowWalther1988} 
 under the strict sign condition $b(t)<0$, $t\in\R$, which is not 
 satisfied in equation \eqref{eq:linvarg}. 
 Nevertheless, the technique of Chow and Walther \cite{ChowWalther1988} can be followed with some modifications. 
We use a result of Mallet-Paret and Sell to replace 
the dimension estimations in \cite{ChowWalther1988}.  
We recall the scalar negative-feedback specialization of
Mallet-Paret and Sell~\cite[Theorem~3.1]{MalletParetSell}.

For $0\ne\phi\in C$, define
$$
    \operatorname{sc}(\phi)
    =
    \sup\Bigl\{
        k\in\N_0:
        \exists\, -1\le\theta_0<\cdots<\theta_k\le0
        \text{ with }
        \phi(\theta_{i-1})\phi(\theta_i)<0,\ 1\le i\le k
    \Bigr\}.
$$
Thus $\operatorname{sc}(\phi)$ is the number of sign changes
of $\phi$, possibly infinite. Set
$$
    V^-(\phi)
    =
    \begin{cases}
        \operatorname{sc}(\phi)
            & \text{ if }\operatorname{sc}(\phi)\text{ is odd or infinite},\\
        \operatorname{sc}(\phi)+1
            & \text{ if }\operatorname{sc}(\phi)\text{ is even}.
    \end{cases}
$$
Whenever $V^-(\phi)<\infty$, one has
$V^-(\phi)\in\{1,3,5,\ldots\}$. 

The condition on $b$, required by \cite[Theorem~3.1]{MalletParetSell} for \eqref{eq:linvarg}, 
is $b(t)<0$ for almost every $t\in\R$. This clearly holds for  $b(t)=-g'(Q(t-1))$, $t\in\R$. 
Under this condition, for any solution $y\colon [-1,\infty)\to\R$ of  \eqref{eq:linvarg}, 
the function $[0,\infty)\ni t\mapsto V^-(y_t)\in \{1,3,5,\ldots\}\cup\{\infty\}$ is nonincreasing. 
The following result is an application of a general result of Mallet-Paret and Sell
to our equation \eqref{eq:linvarg}. 

\begin{proposition}
\label{prop:MPS} Let 
$
    \mathcal P
    =
    \{|\lambda|:\lambda\in\sigma(M_Q)\setminus\{0\}\}
$
denote the set of Floquet moduli of $M_Q$. 
Then there exists a function
$J\colon \mathcal P\to\{1,3,5,\ldots\}$ such that
\begin{itemize}
\item[(i)]  if $0<\rho_1<\rho_2$ belong to $\mathcal P$, then
$J(\rho_1)\ge J(\rho_2)$;
\item[(ii)]  for every $\rho\in\mathcal P$ and
$0\ne\phi\in \mathcal{G}_\rho(M_Q)$,
$V^-(\phi)=J(\rho)$;
\item[(iii)] for every positive odd integer $j$,
$$
    \dim \left(\bigoplus _{{\rho\in\mathcal P,\, J(\rho)=j}}
    {\mathcal G}_\rho(M_Q)
    \right)\le2.
$$
\end{itemize}
\end{proposition}

The following consequence of Proposition \ref{prop:MPS} will be used in this paper. 

\begin{corollary}
\label{cor:MPS}
If $1\in\mathcal P$ and  $V^-(\phi)=1$ for some
$0\ne\phi\in \mathcal{G }_1(M_Q)$,  then $\dim \mathcal{H}_1(M_Q)\le 2$. 
\end{corollary}

\begin{proof}
Suppose there is a $\phi\in \mathcal{G }_1(M_Q)\setminus\{0\}$ with $V^-(\phi)=1$. 
Proposition~\ref{prop:MPS}(ii) gives $J(1)=V^-(\phi)=1$. If
$\rho\in\mathcal P$ and $\rho\ge1$, then
$J(\rho)\le J(1)=1$ by (i). Since $J$ takes positive odd integer values,
$J(\rho)=1$  for all $\rho\in \mathcal{P}$ with $\rho\ge 1$. Consequently, 
$$
\mathcal{H}_1 (M_Q)\subset \bigoplus _{{\rho\in\mathcal P,\, J(\rho)=1}}
    {\mathcal G}_\rho(M_Q),
    $$
and (iii) of Proposition~\ref{prop:MPS} yields $\dim \mathcal{H}_1(M_Q)\le 2$. 
\end{proof}

Combining the above information on the dimension of generalized eigenspaces and 
properties of the characteristic equation from \cite{ChowWalther1988} associated with the Floquet multipliers of 
the periodic solution $Q$ of \eqref{eq:g1}, we prove the hyperbolicity of $Q$ in Section 3. 

The proof of our main result is based on the fact that hyperbolic periodic orbits 
of delay differential equations are preserved under small $C^1$ perturbations. 
This follows from a result of Lani-Wayda~\cite{LaniWayda}  on the persistence of Poincar\'e 
mappings under small $C^1$ perturbations.  
We recall the necessary technicalities from \cite{LaniWayda} with minor notational changes.

For an open $\mathcal{U}\subset C$, let $C^1_b(\mathcal{U},\R)$
 denote the space of bounded $C^1$-mappings $G\colon \mathcal{U}\to\R$ with bounded derivatives, together with 
 the norm 
 $$|G|_{C^1_b(\mathcal{U})}=\max\{\sup_{\phi\in \mathcal{U}} |G(\phi)|, \sup_{\phi\in \mathcal{U}}|DG(\phi)|\}.$$ 
 
Assume that $\mathcal{U}$ is an open and bounded subset of $C$, and 
$F\in C^1_b(\mathcal{U},\R)$ such that $\mathcal{U}\ni \phi\mapsto DF(\phi)\in \mathcal{L}(C,\R)$ is uniformly continuous.  
In addition, suppose that $p:\R\to\R$ is a hyperbolic periodic solution of \eqref{eq:F}
with minimal period $\omega>1$, and $\{p_t\colon t\in [0,\omega]\}\subset \mathcal{U}$. 
Let a closed linear subspace $H\subset C$ of codimension 1 be given so that $p'_0\in C\setminus H$, where 
$p_0'\in C$ is defined by $p'_0(\theta)=p'(\theta)$, $\theta\in[-1,0]$. 
Choose a continuous linear functional $l^*\colon C\to\R$ with $(l^*)^{-1}(0)=H$. 
Fix a $T_*>\omega$. 
Then there exist open balls $U$ centered at $p_0$ in $C$ and 
$\mathcal B$ centered at $F$ in
$C_b^1(\mathcal U,\mathbb R)$, respectively, such that, for all $\psi\in {U}$ and 
$G\in\mathcal B$, for the unique non-continuable solution $x^{\psi,G}:[-1,t_{\psi,G})\to \R$ of the equation 
\begin{equation}
    x'(t)=G(x_t)
    \label{eq:G}
\end{equation}
with initial condition $x^{\psi,G}_0=\psi$, we have $t_{\psi,G}>T_*$; see \cite{LaniWayda}.  
Moreover, by \cite{LaniWayda}, 
 the map
$$
    \Phi\colon [0,T_*]\times U\times\mathcal B\ni(t,\psi, G)\mapsto 
    x^{\psi,G}_t\in C
$$
is continuous and smooth enough so that the Implicit Function Theorem can be applied to the equation 
$l^*(\Phi(t,\psi,G)-p_0)=0$ for $t>0$, $\psi\in U$, $G\in\mathcal{B}$ in a neighborhood of $\omega,p_0,F$. 
It follows that, for sufficiently small radii of the balls $U$ and $\mathcal{B}$, 
there exist an open interval $I\subset(1,T_*)$
containing $\omega$ and a $C^1$-map
$$
    \Theta\colon U\times\mathcal B\to I
$$
such that $\Theta(p_0,F)=\omega$, and for every  $(t,\psi,G)\in I\times U\times\mathcal B$, 
$$
    \Phi(t,\psi,G)\in p_0+ H
    \text{ if and only if }
    t=\Theta(\psi,G). 
$$
For $G\in\mathcal B$, the associated Poincar\'e map is defined by 
$$
    P_G\colon U\cap(p_0+H) \ni \psi\mapsto \Phi(\Theta(\psi,G),\psi,G)\in p_0+H.
 $$  
The point $p_0$ is a fixed point of $P_F$, i.e.,  $P_F(p_0)=p_0$. 

We remark that the hyperbolicity of the periodic solution $p$ is equivalent to the hyperbolicity 
of the fixed point $p_0$ of $P_F$, that is, $DP_F(p_0)$ has no spectrum on the unit circle in $\C$; 
see e.g. \cite{Diekmann, KWW}. 

The following result is part of Theorem 1.8 in \cite{LaniWayda}. 

\begin{proposition}\label{prop:LW-persistence}
    Under the above conditions, choosing the radii of the open balls $U$ and $\mathcal{B}$ sufficiently small, 
    there is a $C^1$ function 
$$
\Psi\colon \mathcal{B}\to p_0+H
$$
such that $\Psi(F)=p_0$, and, for all $G\in\mathcal{B}$, $\Psi(G)$ is the unique fixed point 
 of the Poincar\'e map $P_G$ in $U\cap (p_0+H)$. 
The solution $x^{\Psi(G),G}$ of \eqref{eq:G} with initial function 
$x^{\Psi(G),G}_0=\Psi(G)$ can be extended to a periodic solution with minimal period
$\Theta(\Psi(G),G)\in I$. For every $G\in\mathcal{B}$, the fixed point $\Psi(G)$ of  $P_G$ is hyperbolic. If $G_n\in\mathcal{B}$ and $|G_n-F|_{C^1_b(\mathcal{U})}\to 0$, then 
$\Psi(G_n)\to \Psi(F)=p_0$ in $C$    and 
$\Theta(\Psi(G_n),G_n)\to \Theta(\Psi(F),F)=\omega$ as $n\to\infty$. 
\end{proposition}

The following technical lemma will be used to guarantee that 
the delay $\rho_{k,\sigma}$ in equation \eqref{eq:aux} depends continuously 
on $\sigma$ for a sequence $(k_j)$ of positive integers. 
For $c\in\R$, let $\{c\}$ denote the fractional part of $c$.

\begin{lemma}
\label{lem:integer-selection}
Suppose that $\tau>0$ and
$\tau\ne\frac1{4n}$
for every $n\in\N$. 
There exists a sequence
$ (k_j)_{j=1}^\infty$
in $\N$ such that
$k_j\to\infty$
as $j\to\infty$ and, for every $j\in\N$,
\begin{equation}\label{eq:center-fract}
    \frac14
    \le
    \left\{
        \frac{k_j+1/4}{\tau}
    \right\}
    \le
    \frac34.
\end{equation}
\end{lemma}

\begin{proof}
If $\tau$ is irrational, then $1/\tau$ is irrational, and the
sequence
$
    \{(k+1/4)/\tau\},
$
$k\in\N$, is dense in $[0,1]$. Hence there exists a sequence
$
    (k_j)_{j=1}^\infty
$
in $\N$ such that
$
    k_j\to\infty
$
and \eqref{eq:center-fract} holds.

Suppose now that
$
    \tau=q/p
$
for the relatively primes $p,q\in\N$, that is, $(p,q)=1$. Then
$
    \{p(k+1/4)/q\}
$
is $q$-periodic in $k$, so it is enough to find a 
$
    k_0\in\{0,1,\ldots,q-1\}
$
such that
$
    \left\{
        \frac{k_0 p}{q}+\frac{p}{4q}
    \right\}
    \in
    \left[\frac14,\frac34\right]$. 
    
If $q=1$, then the above condition reduces to
$
    \{p/4\}\in[1/4,3/4].
$
Since
$
    \tau=1/p\ne1/(4n)
$
for every $n\in\N$, the integer $p$ is not divisible by $4$.
Consequently,
$
    \{p/4\}\in\{1/4,1/2,3/4\},
$
and the assertion follows.

Assume $q\ge2$. From $(p,q)=1$, we have 
$$
    \left\{
        kp\pmod q:
        k=0,1,\ldots,q-1
    \right\}
    =
    \{0,1,\ldots,q-1\},
$$
and therefore
$$
    \left\{
        \left\{\frac{kp}{q}\right\}:
        k=0,1,\ldots,q-1
    \right\}
    =
    \left\{
        0,\frac1q,\frac2q,\ldots,1-\frac1q
    \right\}.
$$
Hence, the set 
$$
    \left\{\left\{
        \frac{kp}{q}+\frac{p}{4q}
    \right\}:\,
    k=0,1,\ldots,q-1\right\}
$$
forms a uniform grid on the quotient group $\R/\Z$ (equivalently, on the 
interval $[0,1)$ with endpoints glued). 
Since the distance between any two adjacent grid points is exactly $1/q$, and 
$q\ge 2$, there is a 
$   k_0\in\{0,1,\ldots,q-1\}$
with 
$\left\{
        \frac{k_0 p}{q}+\frac{p}{4q}
    \right\}
    \in
    \left[\frac14,\frac34\right]$. 

Therefore, 
\eqref{eq:center-fract} holds along a sequence $k_j\to\infty$.
\end{proof}

\section{Hyperbolicity of \texorpdfstring{$Q$}{Q} and \texorpdfstring{$Q^\sigma$}{Qsigma}}
\label{sec:KY-hyperbolicity}

Recall from Section 2 that equation \eqref{eq:g1} has a 4-periodic solution 
$Q\colon \R\to\R$ of \eqref{eq:g1} with special symmetry $Q(t+2)=-Q(t)$, $t\in\R$. 
$Q$ is uniquely determined if 
$  Q(-1)=Q(1)=0$ and  $Q(0)>0$ are assumed. In this case  
$Q(t)<0$ for all $t\in (4k+1,4k+3)$, $k\in\Z$; and  
$Q(t)>0$ for all $t\in (4k-1,4k+1)$, $k\in\Z$. 
Hence, using \eqref{eq:g1}, 
\begin{equation}\label{sign-Q'}
 Q'(t)<0 \text{ for all } t\in (4k,4k+2), \text{ and }  
Q'(t)>0 \text{ for all } t\in (4k+2,4k+4),\ k\in\Z.   
\end{equation}
For $\sigma>0$, the function $Q^\sigma:\R\ni t\mapsto \sigma^{-1/\kappa} Q(t/\sigma)\in\R$ is a $4\sigma$-periodic solution of \eqref{eq:gsigma}.

Recall from Section 2 the definition of the linear variational equation of 
\eqref{eq:g1} along $Q$, and the monodromy operator $M_Q$. 
 
First, we prove the hyperbolicity of $Q$. For $\sigma\in(0,1)$, the hyperbolicity of $Q^\sigma$ will be an easy consequence. 

Our proof follows the main idea of Chow--Walther~\cite{ChowWalther1988}. 
However, there are significant differences. 
We have a weaker condition on $b(t)$ in the equation \eqref{eq:linvarg} than that of \cite{ChowWalther1988}.  
We use a result of Mallet-Paret and Sell \cite{MalletParetSell} to replace the dimension estimation 
from \cite{ChowWalther1988}. Then, following  \cite{ChowWalther1988},  
the problem is reduced to the study of a characteristic function, which is obtained from a boundary value problem for a 2-dimensional  ODE.   
 On the one hand, here the homogeneity of $g$ makes 
some steps easier. On the other hand,  \cite{ChowWalther1988} assumes 
that $g'$ decreases on $(0,\infty)$, while our $g'$ increases on $(0,\infty)$,  
and consequently, \cite{ChowWalther1988} obtains stability, and we obtain instability of the periodic orbit. 

\begin{proposition}
\label{prop:Q-hyperbolic}
The periodic solution $Q$ of \eqref{eq:g1} is hyperbolic. It has one Floquet multiplier $\lambda_*$ outside the unit circle; $\lambda_*$ is real, $\lambda_*>1$, and $\dim G_{\lambda_*}(M_{Q})=1$.  
\end{proposition}

\begin{proof} The proof is divided into seven steps. 
    
\emph{Step 1. Reduction of the problem.} 

Recall that $1$ is a Floquet multiplier with eigenfunction $Q'_0\in C$. 
From \eqref{sign-Q'} it follows that $V^-(Q'_0)=1$. Then Corollary~\ref{cor:MPS}
 implies 
\begin{equation}\label{dim<=2}
    \dim \mathcal{H}_1(M_Q)\le 2.
\end{equation}
Let 
$$
N_Q:C_{\mathbb C}\ni \phi\mapsto y_2^\phi\in C_{\mathbb C}
$$ denote the time-$2$ solution
operator of \eqref{eq:linvarg}. Since the coefficient $b$ is
$2$-periodic, we have $N_Q^2=M_Q.$

Suppose that
\begin{equation}\label{condition}
    \begin{aligned}
	 &\text{There exists a } \lambda\in\R \text{ and a solution }y:\R\to\C \text{ of }\eqref{eq:linvarg}\\ 
     &\text{with } \lambda<-1 \text{ and } y(t+2)=\lambda y(t) \text{ for all }t\in\R.
\end{aligned}	
\end{equation}
Equivalently, $y_0\in C_\C$ is an eigenfunction of $N_Q$ with eigenvalue $\lambda$: $N_Qy_0=\lambda y_0$.  
Thus, 
\eqref{condition} implies $M_Qy_0=N_Q^2y_0=\lambda^2 y_0$ with $\lambda^2>1$. 

Under condition \eqref{condition}, $1$ and $\lambda^2$ are different Floquet multipliers 
in $\{w\in\C: |w|\ge 1\}$, and hence $\dim \mathcal{H}_1(M_Q)\ge 2$. 
Taking into account \eqref{dim<=2}, we conclude 
\begin{equation}\label{dim=2}
   \dim \mathcal{H}_1(M_Q)= 2, 
\end{equation}
provided \eqref{condition} holds. 
From the equality \eqref{dim=2}, all statements of 
the proposition follow with $\lambda_*=\lambda^2$. 

Therefore, to complete the proof, it is sufficient to verify \eqref{condition}. 

\medskip

\emph{Step 2. The characteristic function $q$.} 

Set
$
    Y(t)=Q(t-1).
$
Since $g$ is odd and $Q(t-2)=-Q(t)$, equation \eqref{eq:g1} gives
\begin{equation}
    Q'(t)=-g(Y(t)),
    \qquad
    Y'(t)=g(Q(t)).
    \label{eq:Q-planar}
\end{equation}
Set
$$
   b(t)=-g'(Q(t-1))=-(\kappa+1)|Q(t-1)|^\kappa, \quad  a(t)=b(t+1)=-g'(Q(t))=-(\kappa+1)|Q(t)|^\kappa.
$$
Following Chow--Walther~\cite{ChowWalther1988}, for
$\lambda\in\mathbb C\setminus\{0\}$ consider the two-dimensional ODE system 
\begin{equation}
    \begin{pmatrix}u\\z\end{pmatrix}'
    =
    \begin{pmatrix}
        0 & b(t)\\
        \lambda^{-1}a(t) & 0
    \end{pmatrix}
    \begin{pmatrix}u\\z\end{pmatrix}.
    \label{eq:CW-system}
\end{equation}
Let
\begin{equation}\label{eq:S_lambda}
     S^\lambda(t)
    =
    \begin{pmatrix}
        u_1^\lambda(t) & u_2^\lambda(t)\\
        z_1^\lambda(t) & z_2^\lambda(t)
    \end{pmatrix},
    \qquad
    S^\lambda(0)=I_2,
\end{equation}
be its fundamental matrix solution. Since the coefficient matrix in
\eqref{eq:CW-system} has trace zero,
$
    \det S^\lambda(t)=1
$
for all $t\in\mathbb R$. Define
\begin{equation}
    q(\lambda)
    =
    1-\lambda-u_2^\lambda(-1)-\lambda z_1^\lambda(-1).\label{eq:def_q}
\end{equation}
    
The holomorphic dependence of solutions of \eqref{eq:CW-system} on
$\lambda\ne0$ shows that $q$ is holomorphic on
$\mathbb C\setminus\{0\}$. For real $\lambda\ne0$, the matrix
$S^\lambda(t)$, and hence $q(\lambda)$, is real.

\emph{Step 3. 
If $\lambda\ne0$ and $q(\lambda)=0$, then $\lambda$ is an eigenvalue
of $N_Q$.}

Set
$$
    B(\lambda)
    =
    \begin{pmatrix}
        \lambda z_1^\lambda(-1)-1
            & \lambda z_2^\lambda(-1)\\
        u_1^\lambda(-1)
            & u_2^\lambda(-1)-1
    \end{pmatrix}.
$$
Since $\det S^\lambda(-1)=1$, a direct computation gives
$
    \det B(\lambda)=q(\lambda).
$
Thus $q(\lambda)=0$ implies that there exists
$
    0\ne\gamma=(\gamma_1,\gamma_2)\in\ker B(\lambda).
$
Let
$$
    \binom{u(t)}{z(t)}=S^\lambda(t)\gamma.
$$
The relation $B(\lambda)\gamma=0$ is equivalent to
$$
    u(-1)=z(0),
    \qquad
    z(-1)=\lambda^{-1}u(0).
$$
Define $y$ on $[-2,0]$ by
$$
    y(t)
    =
    \begin{cases}
        z(t+1), & -2\le t\le-1,\\
        u(t),   & -1\le t\le0,
    \end{cases}
$$
and extend it to $\mathbb R$ by
$
    y(t+2)=\lambda y(t).
$
The two boundary relations above ensure that this extension is
continuous.

For $-1<t<0$, the first equation in \eqref{eq:CW-system} gives
$$
    y'(t)
    =
    u'(t)
    =
    b(t)z(t)
    =
    b(t)y(t-1).
$$
For $-2<t<-1$, put $s=t+1$. Since
$$
    a(s)=b(s+1)=b(s-1)=b(t),
$$
where the middle equality follows from the $2$-periodicity of $b$,
the second equation in \eqref{eq:CW-system} gives
$$
    y'(t)
    =
    z'(s)
    =
    \lambda^{-1}a(s)u(s)
    =
    b(t)\lambda^{-1}y(t+1)
    =
    b(t)y(t-1).
$$
By the relation $y(t+2)=\lambda y(t)$ and the $2$-periodicity of
$b$, the same identity holds on every translate of these intervals.
Since $t\mapsto b(t)y(t-1)$ is continuous, the integral form of the
equation across the joining points shows that
$
    y\in C^1(\mathbb R)
$
and that \eqref{eq:linvarg} holds for every $t\in\mathbb R$.

Finally, $y\not\equiv0$. Indeed, otherwise $u=z=0$ on $[-1,0]$,
and hence
$
    \gamma=(u(0),z(0))=(0,0),
$
a contradiction. Thus $y_0\ne0$ and
$
    y_2=\lambda y_0.
$
Therefore
$
    N_Qy_0=\lambda y_0,
$
so $\lambda$ is an eigenvalue of $N_Q$.

\medskip

\emph{Step 4. $q(-1)=0$.}

 At $\lambda=-1$,
\eqref{eq:CW-system} becomes the linearization of the planar system
\eqref{eq:Q-planar}. 
For notational simplicity, 
introduce  $S_{-1}(t) = S^\lambda(t)\big|_{\lambda=-1}$, where $S^\lambda(t)$ is given in \eqref{eq:S_lambda}, and set 
\begin{equation*}
     S_{-1}(t)
    =
    \begin{pmatrix}
        u_1(t) & u_2(t)\\
        z_1(t) & z_2(t)
    \end{pmatrix}.
\end{equation*}

Differentiating \eqref{eq:Q-planar} with respect to time shows that
$(Q',Y')$ solves the variational equation along $(Q,Y)$. 
Recall $Q(0)=A>0$ from Section 2.  
Since
$$(Q'(0),Y'(0))=(0,A^{\kappa+1}),$$
the normalized solution
$
    A^{-(\kappa+1)}(Q',Y')
$
of \eqref{eq:CW-system} at $\lambda=-1$ has initial value $(0,1)$. Hence, by the definition of the
second column of $S_{-1}$ and uniqueness,
$$
    \binom{u_2(t)}{z_2(t)}
    =
    A^{-(\kappa+1)}
    \binom{Q'(t)}{Y'(t)}.
$$
Moreover,
$
    (Q'(-1),Y'(-1))=(A^{\kappa+1},0),
$
so
\begin{equation}
    u_2(-1)=1,
    \qquad
    z_2(-1)=0.
    \label{eq:second-column}
\end{equation}
To identify the first column of $S_{-1}$, observe that, for $r>0$, the 
homogeneity of $g$ implies that
$$
    \dfrac rA
    \binom{
        Q\!\left((r/A)^\kappa t\right)
    }{
        Y\!\left((r/A)^\kappa t\right)
    }
$$
is a solution of \eqref{eq:Q-planar} with initial value $(r,0)$.
Differentiating this family with respect to $r$ at $r=A$ gives a solution of the variational equation along $(Q,Y)$ with initial value
$(1,0)$. Hence, by uniqueness and the definition of the first column
of $S_{-1}$,
$$
    u_1(t)
    =
    \frac1A\bigl(Q(t)+\kappa tQ'(t)\bigr),
    \qquad
    z_1(t)
    =
    \frac1A\bigl(Y(t)+\kappa tY'(t)\bigr).
$$
At $t=-1$,
\begin{equation}
    u_1(-1)=-\kappa A^\kappa<0,
    \qquad
    z_1(-1)=-1.
    \label{eq:first-column}
\end{equation}
Together with \eqref{eq:second-column}, this gives
$q(-1)=0.$

\medskip

\emph{Step 5. $q'(-1)>0$.}

For the fundamental matrix solution, we have 
$$
    (S^\lambda)'(t)
    =
    A_\lambda(t)S^\lambda(t),
    \qquad
    A_\lambda(t)
    =
    \begin{pmatrix}
        0 & b(t)\\
        \lambda^{-1}a(t) & 0
    \end{pmatrix}.
$$
Differentiation with respect to $\lambda$ at $\lambda=-1$ shows that
$
    Z(t)
    =
    \left.\frac{\partial}{\partial\lambda} S^\lambda(t)\right|_{\lambda=-1}
$
satisfies
$$
    Z'(t)
    =
    A_{-1}(t)Z(t)
    +
    \left.\frac{\partial}{\partial\lambda}A_\lambda(t)\right|_{\lambda=-1}
    S_{-1}(t).
$$
By the variation-of-constants formula,
$$
 Z(t)=
    S_{-1}(t)Z(0)+S_{-1}(t)
    \int_0^t
    [S_{-1}(s)]^{-1}
    \left.\frac{\partial}{\partial\lambda} A_\lambda(s)\right|_{\lambda=-1}
    S_{-1}(s)\,ds.
$$
Since the initial condition $S^\lambda(0)=I$ is independent of
$\lambda$, we have $Z(0)=0$, so the first term vanishes. Moreover,
$
    \left.\frac{\partial}{\partial\lambda} A_\lambda(t)\right|_{\lambda=-1}
    =
    \begin{pmatrix}
        0 & 0\\
        -a(t) & 0
    \end{pmatrix}.
$
Consequently,
\begin{equation}
    \left.\frac{\partial}{\partial\lambda} S^\lambda(t)\right|_{\lambda=-1}
    =
    S_{-1}(t)
    \int_0^t
    [S_{-1}(s)]^{-1}
    \begin{pmatrix}
        0 & 0\\
        -a(s) & 0
    \end{pmatrix}
    S_{-1}(s)\,ds.
    \label{eq:voc}
\end{equation}
By \eqref{eq:second-column} and \eqref{eq:first-column},
\begin{equation}
    S_{-1}(-1)
    =
    \begin{pmatrix}
        -\kappa A^\kappa & 1\\
        -1 & 0
    \end{pmatrix}.\label{eq:S-1}
\end{equation}  
Moreover, since $\det S_{-1}(s)=1$,
$$
    \left[S_{-1}(s)\right]^{-1}
    =
    \begin{pmatrix}
        z_2(s) & -u_2(s)\\
        -z_1(s) & u_1(s)
    \end{pmatrix},
$$
and hence a direct multiplication gives
\begin{equation}\label{eq:S-1inv}
    \left[S_{-1}(s)\right]^{-1}
    \begin{pmatrix}
        0 & 0\\
        -a(s) & 0
    \end{pmatrix}
    S_{-1}(s)
    =
    a(s)
    \begin{pmatrix}
        u_1(s)u_2(s) & u_2(s)^2\\
        -u_1(s)^2 & -u_1(s)u_2(s)
    \end{pmatrix}.
\end{equation}
From \eqref{eq:def_q} and \eqref{eq:first-column},
$$
    q'(-1)
    =
    -\left.\frac{\partial}{\partial\lambda} u_2^\lambda(-1)\right|_{\lambda=-1}
    +
    \left.\frac{\partial}{\partial\lambda} z_1^\lambda(-1)\right|_{\lambda=-1}.
$$
Evaluating \eqref{eq:voc} at $t=-1$
and using \eqref{eq:S-1}, \eqref{eq:S-1inv}, we obtain
$$
\begin{aligned}
\left.\frac{\partial}{\partial\lambda} u_2^\lambda(-1)\right|_{\lambda=-1}
&=-\kappa A^\kappa
\int_0^{-1}a(s)u_2(s)^2\,ds
-
\int_0^{-1}a(s)u_1(s)u_2(s)\,ds,\\
\left.\frac{\partial}{\partial\lambda} z_1^\lambda(-1)\right|_{\lambda=-1}
&=
-\int_0^{-1}a(s)u_1(s)u_2(s)\,ds.
\end{aligned}
$$
The mixed terms cancel, and therefore
$$
    q'(-1)
    =
    \kappa A^\kappa\int_0^{-1}a(s)u_2(s)^2\,ds
    =
    -\kappa A^\kappa\int_{-1}^{0}a(s)u_2(s)^2\,ds.
$$
Now
$ a(s)<0$
for $-1<s<0$. Since $u_2(-1)=1$, continuity implies that
$u_2$ is nonzero on some nontrivial subinterval of $(-1,0)$.

Therefore, it follows that
$q'(-1)>0.$

\medskip

\emph{Step 6. $\frac{q(\lambda)}{\lambda}\to-1$ if $\lambda\in\R$ and $\lambda\to-\infty$}

If $\lambda\in\R$ and $\lambda\to-\infty$, then 
$$
    \begin{pmatrix}
        0 & b(t)\\
        \lambda^{-1}a(t) & 0
    \end{pmatrix}
    \longrightarrow
    \begin{pmatrix}
        0 & b(t)\\
        0 & 0
    \end{pmatrix}
$$
uniformly in $t\in [-1,0]$.
Hence, by continuous dependence
for linear ODEs, $S^\lambda$ converges uniformly on $[-1,0]$ to the
fundamental matrix solution 
$$  \begin{pmatrix}
        1 & \int_0^tb(s)\,ds\\
        0 & 1
    \end{pmatrix}
$$
of the limiting system
$$
    u'=b(t)z,
    \qquad
    z'=0.
$$
Hence $z_1^\lambda(-1)\to 0$, $u_2^\lambda(-1)\to \int_0^{-1}b(s)\,ds$ as $\lambda\in\R$ and $\lambda\to-\infty$. 
Therefore
$$
    \frac{q(\lambda)}{\lambda}
    =
    \frac1\lambda
    -1
    -\frac{u_2^\lambda(-1)}{\lambda}
    -z_1^\lambda(-1)
    \longrightarrow-1
$$
if $\lambda\in\R$ and $\lambda\to-\infty$. 

\medskip

\emph{Step 7. Conclusion.}

We can now complete the proof of
Proposition~\ref{prop:Q-hyperbolic}. Since
$ q(-1)=0$
and
$ q'(-1)>0,$
we have
$ q(\lambda)<0$
for each real $\lambda<-1$ sufficiently close to $-1$. On the other hand,
Step 6 implies
$q(\lambda)>0$
for all sufficiently large negative real $\lambda$. Hence, by the
intermediate value theorem, there exists a real $\lambda<-1$ such that
$ q(\lambda)=0.$
By Step 3, $\lambda$ is an eigenvalue of $N_Q$. Thus, condition \eqref{condition} holds.

\end{proof}

\begin{proposition}\label{prop:Qsig-hyp} 
Assume $\sigma\in(0,1)$.
The periodic solution $Q^\sigma:\R\ni t\mapsto \sigma^{-1/\kappa}Q(t/\sigma)\in\R$ of \eqref{eq:gsigma} is hyperbolic. The real 
$\lambda_*>1$ is the only Floquet multiplier $\lambda_*$ outside the unit circle; and $\dim G_{\lambda_*}(M_{Q^\sigma})=1$.  
\end{proposition}

\begin{proof}
Fix $\sigma\in(0,1)$. The variational equations along
$Q$ and $Q^\sigma$ are
\begin{align}
    y'(t)
    &=
   b(t)y(t-1),
    \label{eq:var-Q}\\
    z'(t)
    &=c(t)z(t-\sigma),
    \label{eq:var-Qsigma}
\end{align}
respectively, 
where $b(t)=-g'(Q(t-1))=-(\kappa+1)|Q(t-1)|^\kappa$, 
$c(t)=(1/\sigma)b(t/\sigma)$. 
For given $\phi\in C_\C$, $\psi\in C_\C$,  let $y^\phi:[-1,\infty)\to \C$,  $z^\psi:[-1,\infty)\to \C$ 
denote the unique solutions 
of \eqref{eq:var-Q}, \eqref{eq:var-Qsigma} with initial functions $\phi$, $\psi$, respectively.  
Let 
$$
M_Q:C_\C\ni\phi\mapsto y^\phi_4\in C_\C,\quad 
M_{Q^\sigma}:C_\C\ni\psi\mapsto z^\psi_{4\sigma}\in C_\C
$$
be the corresponding monodromy operators.

It is easy to see that $y:\R\to\C$ is a solution of \eqref{eq:var-Q} if and only if 
$z:\R\ni t \mapsto y(t/\sigma)\in\C$ is a solution of  \eqref{eq:var-Qsigma}. 
Therefore, 
for any $\lambda\in\C\setminus\{0\}$, 
\eqref{eq:var-Q} has a nontrivial solution $y:\R\to\C$ 
with $y(t+4)=\lambda y(t)$ for all $t\in\R$ if and only if  \eqref{eq:var-Qsigma} 
has a nontrivial solution $z:\R\to\C$
with $z(t+4\sigma)=\lambda z(t)$ for all $t\in\R$. 
A consequence is that the Floquet multipliers of $Q$ and $Q^\sigma$ 
coincide. 
Then, using Proposition \ref{prop:Q-hyperbolic}, it follows that $1$ and 
$\lambda_*>1$ are the only Floquet multipliers of $Q^\sigma$ in $\{w\in\C:|w|\ge 1\}$; and it remains to prove that 
the generalized eigenspaces $G_1(M_{Q^\sigma})$ and $G_{\lambda_*}(M_{Q^\sigma})$ are one-dimensional. 

Let $\lambda\in\C\setminus\{0\}$ be a Floquet multiplier. 
Define the linear bounded operator $B:C_\C\to C_\C$ by 
$$
(B\phi)(\theta)=\phi(\sigma\theta), \quad -1\le\theta\le 0. 
$$

Let $\psi\in C_\C$ be given. 
The function $y:[-1,\infty)\ni t\mapsto z^\psi(\sigma t)\in\C$ is a solution of \eqref{eq:var-Q} satisfying 
$y_0=B\psi$. 
By uniqueness, $y=y^{B\psi}$, and 
\begin{equation*}
 y^{B\psi}(t)=z^\psi(\sigma t) \qquad (t\in[-1,\infty)).
\end{equation*}
Hence, it follows that 
\begin{equation*}
    \begin{aligned}
        \left(BM_{Q^\sigma}(\psi)\right)(\theta)&=\left(Bz^\psi_{4\sigma}\right)(\theta)=
        z^\psi_{4\sigma}(\sigma\theta)=z^\psi(4\sigma+\sigma\theta)\\
        &=y^{B\psi}(4+\theta)=\left( M_Q(B\psi) \right)(\theta) \qquad (-1\le\theta\le 0), 
    \end{aligned}
\end{equation*}
that is, 
\begin{equation*}
    BM_{Q^\sigma}=M_Q B.
\end{equation*}
From this equality, for any $j\in\N$, 
$$
B(M_{Q^\sigma}-\lambda I)^j=(M_Q-\lambda I)^j B,
$$
and consequently 
\begin{equation}\label{B-map}
  B(G_\lambda(M_{Q^\sigma }))\subset G_\lambda(M_Q).
\end{equation}

We claim that the operator $B$, restricted to $G_\lambda(M_{Q^\sigma })$, is injective. 
Suppose $\phi\in G_\lambda(M_{Q^\sigma })$ and $B\phi=0$. 
From $B\phi=0$ we have $\phi(\theta)=0$ for all $\theta\in[-\sigma,0]$, and 
using equation \eqref{eq:var-Qsigma}, $z^\phi(t)=0$ for all $t\ge 0$. 
Choose $N\in\N$ such that $\sigma N\ge 1$. Then 
$M_{Q^\sigma}^N\phi=0$.
The generalized eigenspace $G_\lambda(M_{Q^\sigma })$ is invariant 
under $M_{Q^\sigma}$, and the spectrum of the restriction 
$M_{Q^\sigma}|_{G_\lambda(M_{Q^\sigma })}$ is $\{\lambda\}$; 
see e.g. Chapter 8 in \cite{Ha-VL}.
Consequently, both  $M_{Q^\sigma}$ and $M_{Q^\sigma}^N$ are injective 
on $G_\lambda(M_{Q^\sigma })$. 
Then $M_{Q^\sigma}^N\phi=0$ implies $\phi=0$. 
Thus, $B$ is injective on $G_\lambda(M_{Q^\sigma })$. 

Using \eqref{B-map} and the injectivity of the restriction of the linear bounded $B$ to  $G_\lambda(M_{Q^\sigma })$, it follows that 
$$
\dim G_\lambda(M_{Q^\sigma })\le \dim G_\lambda(M_{Q}).
$$
Hence, by $\dim G_1(M_{Q})=1=\dim G_{\lambda_*}(M_{Q})$, we conclude 
that, the generalized eigenspaces of the Floquet multipliers $1$ and $\lambda_*$ of $Q^\sigma$ are one-dimensional. 
\end{proof}

\section{Proof of the main result}
\label{sec:main-proof}

\emph{Step 1. An auxiliary equation.}

It is easy to see that, for given $a,\tau,\kappa$, 
equation \eqref{eq:main} has a $T$-periodic solution $x$ 
with $T=T_{k,\sigma}=\tfrac{\tau}{k+\sigma}$, for some $k\in\N_0$ and $\sigma\in (0,1)$, 
if and only if 
$u:\R\ni t\mapsto T^{1/\kappa}x(Tt)\in\R$ is a $1$-periodic $C^1$ function satisfying
\begin{equation}\label{eq:u-ksigma}
u'(t)=aT_{k,\sigma}\left[u(t)-u\left(t-1/{T_{k,\sigma}}\right)\right]-g(u(t-\sigma-k)).
\end{equation}
For $1$-periodic $C^1$ functions $u$, \eqref{eq:u-ksigma} is equivalent 
to 
\begin{equation}\label{eq:u-sigma}
u'(t)=aT_{k,\sigma}\left[u(t)-u\left(t-\left\{ 1/ {T_{k,\sigma}}\right\}\right)\right]-g(u(t-\sigma)),
\end{equation}
where $\{\cdot\}$ denotes the fractional part. 
Fixing a  $\sigma_0\in (\frac{1}{4},\frac{1}{3})$ and assuming that 
the $1$-periodic $u$ satisfies \eqref{eq:u-sigma}, 
the function 
$$v:\R \ni t\mapsto\left(\frac{\sigma}{\sigma_0}\right)^{1/\kappa}u\left(\frac{\sigma}{\sigma_0}t\right)\in\R
$$
is  $\frac{\sigma_0}{\sigma}$-periodic and satisfies the auxiliary equation 
\begin{equation}\label{eq:v-aux}
v'(t)=\alpha_{k,\sigma}\left[v(t)-v\left(t-\rho_{k,\sigma}\right)\right]-g(v(t-\sigma_0)),
\end{equation}
where 
\begin{equation}\label{eq:alpha-k,rho-k}
    \alpha_{k,\sigma}=\frac{a\tau\sigma}{\sigma_0(k+\sigma)},\quad \rho_{k,\sigma}=\frac{\sigma_0}{\sigma}\left\{\frac{k+\sigma}{\tau}\right\}.
\end{equation}

It is also clear that if we find the parameters $k\in\N_0$ and $\sigma\in (0,1)$ such that the auxiliary equation 
 \eqref{eq:v-aux} has a $\frac{\sigma_0}{\sigma}$-periodic solution $v$, 
 then 
$x:\R\ni t\mapsto\left(\frac{\sigma_0}{\sigma T}\right)^{1/\kappa}v\left(\frac{\sigma_0}{\sigma T}t\right)\in\R$ is a $T$-periodic solution 
of \eqref{eq:main}
 with $T=T_{k,\sigma}=\tfrac{\tau}{k+\sigma}$. 

We distinguish two cases according to 
$\tau=\frac1{4n}$
for some $n\in\N$, or not. 

\bigskip

\emph{Step 2. 
The case $\tau=\frac{1}{4n}$ for some $n\in\N$.}

Using $\tau=\frac{1}{4n}$ and 
choosing $\sigma=\frac14$, $T_{k,1/4}=\tfrac{1}{n(4k+1)}$,   
$k\in\N$.
Then 
$1/T_{k,1/4}=n(4k+1)\in\N$, and equation \eqref{eq:u-sigma} reduces to 
\begin{equation*}
    u'(t)=-g\left(u\left(t-\frac14\right)\right), 
\end{equation*}
for which $u(t)=4^{1/\kappa}Q(4t)$ is a $1$-periodic solution. 
Consequently, for every $k\in\N_0$, 
$$
x_k:\R\ni t\mapsto \left[4n(4k+1)\right]^{1/\kappa}Q\left(4n(4k+1)\right)
\in\R
$$
is a $\frac{1}{4n(4k+1)}$-periodic solution with amplitude 
$\left[4n(4k+1)\right]^{1/\kappa}A$, where $A$ is given in Section 2. 

Thus, in case $\tau=\frac{1}{4n}$ for some $n\in\N$, the statements of Theorem \ref{mainresult} are satisfied. 

\bigskip

In the rest of the proof, suppose 
\begin{equation}\label{eq:tau-nonresonance}
    \tau\ne\frac1{4n}
    \qquad
    \text{for every }n\in\N.
\end{equation}

\bigskip

\emph{Step 3. Properties of the delay term $\rho_{k,\sigma}$.}

By \eqref{eq:tau-nonresonance}, Lemma \ref{lem:integer-selection} 
gives the existence of a sequence
$ (k_j)_{j=1}^\infty$
in $\N$ such that
$k_j\to\infty$
as $j\to\infty$ and, for every $j\in\N$,
\begin{equation}\label{eq:kj}
    \frac14
    \le
    \left\{
        \frac{k_j+1/4}{\tau}
    \right\}
    \le
    \frac34.
\end{equation}

For the fixed $\sigma_0\in (\frac14,\frac13)$, choose a $\gamma\in(3\sigma_0,1) $ and  
an 
$ \varepsilon_0\in\left(0,\frac18\right)$ 
so  that 
\begin{equation}\label{eps-0}
    \sigma_0
    \frac{\frac34+\varepsilon_0}
         {\frac14-\varepsilon_0}
    <\gamma.
\end{equation}
Set $\delta=\min\{\tau\varepsilon_0,\varepsilon_0\}$ and  
$I_{1/4,\delta}=[1/4-\delta,1/4+\delta]$. 

We claim that, for every $j\in\N$ and for every $\sigma\in I_{1/4,\delta}$, 
\begin{equation}\label{rho-k-sigma}
    \frac1{12}
    <
    \rho_{k_j,\sigma}
    <\gamma<1
\end{equation}
holds. 
Moreover, for every $j\in\N$, the map 
\begin{equation}\label{rhokj-cont}
  I_{1/4,\delta}\ni\sigma\mapsto 
\rho_{k_j,\sigma}\in \R  \text{ is continuous}.
\end{equation}

Let $j\in\N$ and $\sigma\in  I_{1/4,\delta}$. Then we have
\begin{equation*}
  \left|
        \frac{\sigma-1/4}{\tau}
    \right|
    \le
    \frac{\delta}{\tau}
    \le
    \varepsilon_0,   
\end{equation*}
and hence, by using \eqref{eq:kj},
\begin{equation}\label{eq:kjbouns}
     0
    <
    \frac14-\varepsilon_0
    \le  \left\{
        \frac{k_j+1/4}{\tau}
    \right\}
    +\frac{\sigma-1/4}{\tau}
    \le
    \frac34+\varepsilon_0
    <1.
\end{equation}
Let $[c]$ denote the integer part of $c\in\R$. 
The equality
\begin{equation}
 \frac{k_j+\sigma}{\tau}
    =
    \frac{k_j+1/4}{\tau}+\frac{\sigma-1/4}{\tau}
    =\left[ \frac{k_j+1/4}{\tau} \right]+\left\{ \frac{k_j+1/4}{\tau}\right\}+\frac{\sigma-1/4}{\tau}
\end{equation}
together with \eqref{eq:kjbouns} yields 
\begin{equation}\label{eq:kj+sigma}
    \left\{\frac{k_j+\sigma}{\tau}\right\}
    =
    \left\{ \frac{k_j+1/4}{\tau}\right\}+\frac{\sigma-1/4}{\tau}
    \in\left(\frac14-\varepsilon_0,  \frac34+\varepsilon_0\right).   
\end{equation}
Thus, the value of $\frac{k_j+\sigma}{\tau}$ does not cross any integer as $j\in\N$ is fixed and  $\sigma$ varies in
$I_{1/4,\delta}$.
From \eqref{eq:kj+sigma} it also follows that, for every $j\in\N$,  
 the map 
$
 I_{1/4,\delta}\ni    \sigma\mapsto\{(k_j+\sigma)/\tau\}\in (0,1)
$
is affine, and hence continuous. 
Using
$
    \rho_{k_j,\sigma}
    =
    \frac{\sigma_0}{\sigma}
    \left\{
        \frac{k_j+\sigma}{\tau}
    \right\}
$, we obtain \eqref{rhokj-cont}. 

For $j\in\N$, $\sigma\in I_{1/4,\delta}\subset [1/4-\varepsilon_0,1/4+\varepsilon_0]$, 
from \eqref{eq:kj+sigma}, and using the choices of $\sigma_0$, $\gamma$, $\varepsilon_0$, and $\delta$ , it follows that 
$$
\frac{1}{12}<\sigma_0\frac{1/4-\varepsilon_0}{1/4+\varepsilon_0}\le\rho_{k_j,\sigma}\le \sigma_0 \frac{3/4+\varepsilon_0}{1/4-\varepsilon_0}<\gamma<1.
$$
Therefore, \eqref{rho-k-sigma} holds.

\bigskip

\emph{Step 4. Persistence of periodic orbits near $Q^{\sigma_0}$.}

By Proposition~\ref{prop:Qsig-hyp}, $Q^{\sigma_0}$ is a hyperbolic
periodic solution of \eqref{eq:gsigma} with $\sigma=\sigma_0$. 
Its minimal period is $4\sigma_0>1$. 
Define the linear functional 
$ l^*\colon C\ni \phi\mapsto \phi(-\sigma_0)\in\mathbb R$, and  
 set
$    H   =\ker l^*=    \{\phi\in C:\phi(-\sigma_0)=0\}.$
Since
$ (Q^{\sigma_0})'(-\sigma_0)
    =
    \sigma_0^{-1-1/\kappa}Q'(-1)
    \ne0$, we have 
$    (Q^{\sigma_0})'_0\notin H.$

Define $F:C\ni\phi\mapsto -g(\phi(-\sigma_0))\in\R$. Its derivative 
$DF$ is given by 
$DF(\phi)\psi=-g'(\phi(-\sigma_0))\psi(-\sigma_0)$, $\phi\in C$, $\psi\in C$. 
Since
$g'(s)=(\kappa+1)|s|^\kappa$, $s\in\R$, 
is uniformly continuous on bounded subsets of $\mathbb R$, for any bounded open set $\mathcal{U}\subset C$, the map 
$DF\colon\mathcal U\to\mathcal L(C,\mathbb R)$
is uniformly continuous.

Choose a $T_*>4\sigma_0$ and a bounded open neighborhood
$\mathcal U\subset C$ such that
$    \{Q^{\sigma_0}_t:0\le t\le 4\sigma_0\}\subset\mathcal U$. 
Clearly, 
$F|_{\mathcal U}\in C_b^1(\mathcal U,\mathbb R)$, and its Fr\'echet derivative  
$D(F|_{\mathcal U})$ is uniformly continuous.

Introduce the open balls 
$$
U=\{\phi\in C:\|\phi-Q^\sigma_0\|<R_1\},\quad \mathcal B=\{G\in C^1_b(\mathcal U,\R): |G-F|_{C^1_b(\mathcal{U})}<R_2\}
$$
in $C$, $C^1_b(\mathcal U,\R)$ 
with radii $R_1$, $R_2$ centered at $Q^\sigma_0$, $F$, respectively.  
Proposition~\ref{prop:LW-persistence} and the construction preceding it give that, for sufficiently small $R_1>0$ and $R_2>0$, 
there exist an open interval $I$ containing $4\sigma_0$ and $C^1$-maps 
$$
\Theta:U\times \mathcal B\to I,\quad \Psi:\mathcal B\to Q^{\sigma_0}_0+H
$$
such that 
\begin{equation}\label{eq:Theta-Psi}
    \Theta(Q^{\sigma_0}_0,F)=4\sigma_0,\quad \Psi(F)=Q^{\sigma_0}_0,
\end{equation}
and, for all $G\in\mathcal{B}$, the point $\Psi(G)$ is the unique fixed point of the Poincar\'e-map $P_G$ in 
$U\cap(Q^{\sigma_0}_0+H)$. 

For $j\in\N$ and $\sigma\in I_{1/4,\delta}$, define the map $F_{j,\sigma}:C\to\R$ by 
\begin{equation}\label{eq:Fjsigma}
    F_{j,\sigma}(\phi) =
    \alpha_{k_j,\sigma}
    \bigl[
        \phi(0)-\phi(-\rho_{k_j,\sigma})
    \bigr]-
    g(\phi(-\sigma_0)),
\end{equation} 
where $\alpha_{k_j,\sigma}$ and $\rho_{k_j,\sigma}$ are given in 
\eqref{eq:alpha-k,rho-k} with $k=k_j$. 
Note that, for fixed $a>0$, $\tau>0$, 
\begin{equation}\label{alphato0}
    \alpha_{k_j,\sigma}=\frac{a\tau\sigma}{\sigma_0(k_j+\sigma)} \to 0 \text{ as }j\to\infty \text{ uniformly in }\sigma\in I_{1/4,\delta}. 
\end{equation}
For fixed $j\in\N$ and $\sigma\in I_{1/4,\delta}$, $F_{j,\sigma}(\phi)-F(\phi)=\alpha_{k_j,\sigma}
    \bigl[
        \phi(0)-\phi(-\rho_{k_j,\sigma})
    \bigr]$ is linear. Hence  
$F_{j,\sigma}|_\mathcal{U}\in C^1_b(\mathcal{U},\R)$. In addition, it is clear that 
$$    |F_{j,\sigma}(\phi)-F(\phi)|  \le   2\alpha_{k_j,\sigma}\|\phi\| \quad (\phi\in C),
$$
and, by  
$   \bigl(  DF_{j,\sigma}(\phi)-DF(\phi) \bigr)\psi
    =    \alpha_{k_j,\sigma}\bigl[
        \psi(0)-\psi(-\rho_{k_j,\sigma})\bigr],$ $\phi,\psi \in C$, 
$$
    \bigl\|    DF_{j,\sigma}(\phi)-DF(\phi)
    \bigr\|\le 2\alpha_{k_j,\sigma}.
$$
Since $\mathcal U$ is bounded, these estimates together with
\eqref{alphato0} give
\begin{equation}\label{eq:F-uniform}
    \sup_{\sigma\in I_{1/4,\delta}}
    |F_{j,\sigma}-F|_{C^1_b(\mathcal{U})}
    \longrightarrow0
    \qquad
    \text{as }j\to\infty.
\end{equation}

By \eqref{eq:F-uniform}, there exists a $j_0\in\N$ such that, for
every $j\ge j_0$ and every
$ \sigma\in I_{1/4,\delta},$ 
the restriction of $F_{j,\sigma}$ to $\mathcal U$ belongs to
$\mathcal B$. We suppress this restriction from the notation. Set
\begin{equation}\label{eq:phi-omega}
    \varphi_{j,\sigma}=    \Psi(F_{j,\sigma}),
    \qquad    \omega_{j,\sigma}
    =    \Theta(\varphi_{j,\sigma},F_{j,\sigma}).
\end{equation}
Note that equation $v'(t)=F_{j,\sigma}(v_t)$ is our auxiliary equation \eqref{eq:v-aux} 
with $k=k_j$.  
Using Proposition 2.3, for every $j\ge j_0$ and every
$ \sigma\in I_{1/4,\delta},$ 
the solution   $v^{j,\sigma}$ of equation \eqref{eq:v-aux} with $k=k_j$ and   initial function $ v^{j,\sigma}_0=\varphi_{j,\sigma}$ can be extended 
to a periodic solution with minimal period $\omega_{j,\sigma}\in I$. 
Proposition 2.3 also guarantees that $v^{j,\sigma}$ is a hyperbolic periodic solution. 

Since $\Psi$ is continuous at $F$, \eqref{eq:F-uniform} implies
\begin{equation}\label{eq:phi-uniform}
    \sup_{\sigma\in I_{1/4,\delta}} \left\|  \varphi_{j,\sigma}
        -
        Q^{\sigma_0}_0 \right\|
    \longrightarrow0  \qquad  \text{as }j\to\infty.
\end{equation}
From the above construction, it is clear that $\varphi_{j,\sigma}\in U\cap (Q^{\sigma_0}_0+H)$, and 
\begin{equation}\label{eq:fixed-point-localization}
    \|\varphi_{j,\sigma}-Q^{\sigma_0}_0\|
    <R_1
\end{equation}
for every $j\ge j_0$ and every
$  \sigma\in I_{1/4,\delta}$. 

Combining the continuity of $\Theta:U\times \mathcal B\to I$, 
the equality $\Theta(Q^{\sigma_0}_0,F)=4\sigma_0$ in \eqref{eq:Theta-Psi}, and  
\eqref{eq:F-uniform}, \eqref{eq:phi-uniform}, it follows that 
\begin{equation}\label{eq:omega-uniform}
    \sup_{\sigma\in I_{1/4,\delta}}
    |\omega_{j,\sigma}-4\sigma_0|
    \longrightarrow0
    \qquad
    \text{as }j\to\infty.
\end{equation}

\medskip

\emph{Step 5. $
 I_{1/4,\delta}\ni   \sigma\mapsto\omega_{j,\sigma}\in I$ is continuous.} 

Since $4\sigma_0\in I$ and $I$ is open, we can choose $\eta>0$ such that
$
    [4\sigma_0-\eta,4\sigma_0+\eta]\subset I.
$
By \eqref{eq:phi-uniform} and \eqref{eq:omega-uniform}, increasing $j_0$ if necessary, we may
assume that 
$\|\varphi_{j,\sigma}-Q_0^{\sigma_0}\|<R_1/2$ and 
$
   |\omega_{j,\sigma}-4\sigma_0|<\eta$
for every $j\ge j_0$ and $\sigma\in I_{1/4,\delta}$. Fix a
$j\in\N$ with $j\ge j_0$. 

For the continuity of 
$
 I_{1/4,\delta}\ni   \sigma\mapsto\omega_{j,\sigma}\in I
$, it  is enough to prove that if, for a sequence 
 $(\sigma_m)_{m=1}^\infty$  in $I_{1/4,\delta}$, there are 
 $\widehat\sigma\in I_{1/4,\delta}$ and $\widehat{\omega}\in[4\sigma_0-\eta,4\sigma_0+\eta]$ such that 
 $\sigma_m\to\widehat\sigma$ and 
$\omega_{j,\sigma_m}\to \widehat{\omega}$ as $m\to\infty$, then 
$\widehat{\omega}=\omega_{j,\widehat\sigma}$. 

Let a sequence 
 $(\sigma_m)_{m=1}^\infty$ be given with 
 $\sigma_m\to\widehat\sigma$ and 
$\omega_{j,\sigma_m}\to \widehat{\omega}$ as $m\to\infty$. 

As $j$ is fixed, to ease the notation, for $m\in\N$, introduce 
$$
v^m=v^{j,\sigma_m},\  \varphi_m=\varphi_{j,\sigma_m},\ \omega_m=\omega_{j,\sigma_m},\ 
\alpha_m=\alpha_{k_j,\sigma_m},\ \widehat\alpha= \alpha_{k_j,\widehat\sigma},\ 
\rho_m=\rho_{k_j,\sigma_m},\ \widehat\rho= \rho_{k_j,\widehat\sigma}. 
$$
It is easy to see from \eqref{eq:alpha-k,rho-k} with $k=k_j$ and from Step 3 that 
\begin{equation}\label{alpha-m,rho-m}
    \alpha_m\to \widehat\alpha \quad\text{ and }\quad \rho_m\to \widehat\rho
    \quad\text{ as }\quad m\to\infty. 
\end{equation}
Let $k_\alpha>0$ be an upper bound for 
$(\alpha_m)_{m=1}^\infty$. 

Now $v^m:\R\to\R$ is an $\omega_m$-periodic solution of the equation
\begin{equation}\label{eq:vm}
   (v^m)'(t)=\alpha_m[v^m(t)-v^m(t-\rho_m)]-g(v^m(t-\sigma_0)) 
\end{equation}
with $v^m_0=\varphi_m$, $m\in\N$. 
Equivalently, using the variation-of-constants formula for ODEs, 
the $\omega_m$-periodic $v^m$ satisfies  $v^m_0=\varphi_m$ and the integral equation 
\begin{equation}\label{inteq:vm}
   v^m(t)=e^{\alpha_m(t-t_0)}v^m(t_0)-\int_{t_0}^t e^{\alpha_m(t-s)} 
   \left[ \alpha_m v^m(s-\rho_m) +g(v^m(s-\sigma_0)) \right]\,ds 
\end{equation}
for all $t_0,t$ with $-\infty <t_0<t<\infty$, $m\in\N$. 

From Step 3, we have $\rho_m>\frac{1}{12}$ for all $m\in\N$. 
Then, from equation \eqref{inteq:vm} with $t\ge 1/12$ and $t_0=t-1/12$, 
it easily follows that 
\begin{equation}\label{eq:step}
\begin{aligned}
     \sup_{-1\le s\le t}|v^m(s)|
     &\le 
    e^{k_\alpha/(12)}\left(1+
\frac{k_\alpha}{12}
+ \frac{1}{12}\|v^m_{t-1/12}\|^{\kappa}\right)\|v^m_{t-1/12}\|\\
&\le e^{k_\alpha/(12)}\left(1+
\frac{k_\alpha}{12}
+ \frac{1}{12}\sup_{-1\le s\le t-1/12}|v^m(s)|^{\kappa}\right)
\sup_{-1\le s\le t-1/12}|v^m(s)|.
\end{aligned}
\end{equation}
By \eqref{eq:fixed-point-localization}, $\|v^m_0\|=\|\varphi_m\|\le \|Q_0^{\sigma_0}\|+R_1$ for all $m\in\N$. So, there is a uniform bound for $\|v^m_0\|$. 
Therefore, inequality \eqref{eq:step} with $t=1/12$ and $\|v^m_0\|\le\|Q_0^{\sigma_0}\|+R_1$, yields a uniform bound for $\sup_{-1\le s\le 1/12}|v^m(s)|$, 
that is, the same bound for all $m\in\N$. Choose an $i\in\N$ with $i\ge 12(4\sigma_0+\eta)$. 
Applying inequality \eqref{eq:step} repeatedly with $t=1/12,2/12,\ldots,i/12$, 
we obtain the existence of a $K>0$ such that, for all $m\in\N$,  
$$
    |v^{m}(t)|
    \le K
    \qquad
  (  -1\le t\le4\sigma_0+\eta).
$$
Since $\omega_{m}\le4\sigma_0+\eta$ and
$v^{m}$ is $\omega_m$-periodic, the above inequality holds for all
$t\in\mathbb R$.
Then equation \eqref{eq:vm} gives a constant $L>0$ such
that
$ |(v^{_m})'(t)|\le L$
for all $t\in\mathbb R$ and for all $m\in\N$,. 

We can apply the Arzel\`a--Ascoli theorem and the diagonalization process 
to find a subsequence of $(v^{m})$, which we denote again by $(v^{m})$, 
and a continuous function 
$w\colon\mathbb R\to\mathbb R$ such that $v^m(t)\to w(t)$ as $m\to\infty$ 
uniformly on compact subintervals of $\R$. Moreover, $|w(t)|\le K$, $t\in\R$.  
Then, we have 
$$
|g(v^m (s-\sigma_0))-g(w(s-\sigma_0))|\le \max_{|\xi|\le K}|g'(\xi)|\,|v^m(s-\sigma_0)-w(s-\sigma_0)|\to 0 $$
as $m\to\infty$ uniformly for $s$ in a compact interval. 
Using the uniform bound $L$ for the derivatives $(v^m)'$, and  $\rho_m\to\widehat\rho$ as well, 
we obtain 
$$
\begin{aligned}
\left|
v^{m}
    \left(s-\rho_{m}\right)-
w    \left(s-\widehat\rho\right)\right|
&
\le |v^m(s-\rho_m)-v^m(s-\widehat\rho)|+|v^m(s-\widehat\rho)-w(s-\widehat\rho)|
\\
&\le
L|\rho_m-\widehat\rho|
+
|v^m(s-\widehat\rho)-w(s-\widehat\rho)|
\to 0 
\end{aligned}
$$
as $m\to\infty$ uniformly for $s$ in a compact interval. 
These uniform convergences and $\alpha_m\to \widehat\alpha$ 
imply that we can let $m\to\infty $ in the integral                                    equation \eqref{inteq:vm} to find 
\begin{equation}\label{inteq:w}
   w(t)=e^{\widehat\alpha(t-t_0)}w(t_0)-\int_{t_0}^t e^{\widehat\alpha(t-s)} 
   \left[\widehat\alpha w(s-\widehat\rho) +g(w(s-\sigma_0)) \right]\,ds 
\end{equation}
for all $t_0,t$ with $-\infty <t_0<t<\infty$, $m\in\N$. 
From equation \eqref{inteq:w} it follows that $w$ is $C^1$ smooth 
and satisfies 
\begin{equation}\label{eq:w}
   w'(t)=\widehat\alpha[w(t)-w(t-\widehat\rho)]-g(w(t-\sigma_0)) 
\end{equation}
for all $t\in\R$. 
The  uniform bound $L$ for the derivatives $(v^m)'$ and the $\omega_m$-periodicity of $v^m$ yield
$$
\begin{aligned}
  |w(t+\widehat\omega)-w(t)|&\le
    |w(t+\widehat\omega)-v^{m}(t+\widehat\omega)|+ |v^m(t+\widehat\omega)-v^m(t+\omega_m)| +
    |v^m (t)-w(t)|\\
    &\le  
    |w(t+\widehat\omega)-v^{m}(t+\widehat\omega)|+ L|\widehat\omega-\omega_m| +
    |v^m (t)-w(t)|.
\end{aligned}
$$
Letting $m\to\infty$ gives
$w(t+\widehat\omega)=w(t)$ 
for every $t\in\mathbb R$. 
Moreover,
$   \varphi_{m} = v^{m}_0 
       \to w_0$
as $m\to\infty$. 
Since each $\varphi_{m}$ belongs to
$Q^{\sigma_0}_0+H$ and  $\|\varphi_m-Q_0^{\sigma_0}\|<R_1/2$ $w_0$,  we conclude 
$ w_0\in  U\cap(Q^{\sigma_0}_0+H).$ 
The period $\widehat\omega$ of $w$ is in $[4\sigma_0-\eta,4\sigma_0+\eta]\subset I$ because $\omega_m\to\widehat\omega$ and $\omega_m\in 
(4\sigma_0-\eta,4\sigma_0+\eta)$. 

Thus, $w:\R\to\R$ is an $\widehat\omega$-periodic solution of the equation 
$v'(t)=F_{j,\widehat\sigma}(v_t)$ with 
$ w_0\in  U\cap(Q^{\sigma_0}_0+H)$ and $\widehat\omega\in I$. 
From $j\ge j_0$, one gets $F_{j,\widehat\sigma}\in \mathcal{B}$ by $j\ge j_0$.

Therefore, according to Section 2, 
for the map $\Theta:U\times\mathcal{B}\to I$ we have 
$\Theta(w_0,F_{j,\widehat\sigma})=\widehat\omega$, and 
$w_0$ is a fixed point of the Poincar\'e map  
$P_{F_{j,\widehat\sigma}}:U\cap(Q^{\sigma_0}_0+H)\to Q^{\sigma_0}_0+H$. 
On the other hand, by Proposition~\ref{prop:LW-persistence}, 
the unique fixed point of the Poincar\'e map  
$P_{F_{j,\widehat\sigma}}$ in $U\cap(Q^{\sigma_0}_0+H) $ 
is $\Psi(F_{j,\widehat{\sigma}})$, implying  
$w_0=\Psi(F_{j,\widehat\sigma})$. 
Using \eqref{eq:phi-omega} and the equalities 
$w_0=\Psi(F_{j,\widehat\sigma})$, 
$\Theta(w_0,F_{j,\widehat\sigma})=\widehat\omega$, we conclude
$$
    \omega_{j,\widehat\sigma}=\Theta(\Psi(F_{j,\widehat\sigma}),F_{j,\widehat\sigma})
    =\Theta(w_0,F_{j,\widehat\sigma})
    =\widehat\omega.
$$
Consequently,  $
 I_{1/4,\delta}\ni   \sigma\mapsto\omega_{j,\sigma}\in I
$
is continuous. 

\medskip

\emph{Step 6. Period matching.}

By Step 1, for each sufficiently large $j$, we have to find a 
$\sigma \in I_{1/4,\delta}$ such that 
$\omega_{j,\sigma}=\frac{\sigma_0}{\sigma}$. 
Equivalently, we need a zero of the function 
$$
\beta_j:I_{1/4,\delta}\ni\sigma\mapsto\frac{\sigma_0}{{\omega_{j,\sigma}}}-\sigma\in\R 
$$
for all sufficiently large $j$. 
By \eqref{eq:omega-uniform},  
$$
\frac{\sigma_0}{\omega_{j,\sigma}}\to \frac{1}{4} \text{ as }
j\to\infty \text{ uniformly in }\sigma\in I_{1/4,\delta}. 
$$
Hence 
$$
\lim_{j\to\infty }\beta_j\left(\frac{1}{4}-\delta\right)=\delta 
\text{ and  }
\lim_{j\to\infty }\beta_j\left(\frac{1}{4}+\delta\right)=-\delta .
$$
Then there exists a $j_1\ge j_0$ such that, for all $j\ge j_1$, 
$\beta_j(\frac14+\delta)<0< \beta_j(\frac14-\delta)$. 
Therefore, for each $j\ge j_1$, by Step 5 and the intermediate value theorem,  there exists a $\sigma_*(j) \in I_{1/4,\delta} $ 
such that 
$\omega_{j,\sigma_*(j)}=\frac{\sigma_0}{\sigma_*(j)}$.

So, in case $\tau\ne \frac{1}{4n}$ for all $n\in\N$, for every $j\in\N$ with  $j\ge j_1$, the function $v^{j,\sigma_*(j)}:\R\to\R$ is 
a $\frac{\sigma_0}{\sigma_*(j)}$-periodic solution
of the auxiliary equation 
 \eqref{eq:v-aux} with $\sigma=\sigma_*(j)$.  
Then, by Step 1, for every $j\in\N$ with  $j\ge j_1$, 
 the function 
$$
x:\R\ni t\mapsto\left(\frac{\sigma_0}{\sigma T}\right)^{1/\kappa}v\left(\frac{\sigma_0}{\sigma T}t\right)\in\R
$$ is a $T$-periodic solution 
of \eqref{eq:main}
 with 
 $$
 T=T_{k_j,\sigma_*(j)}=\frac{\tau}{k_j+\sigma_*(j)}.
 $$
From $\sigma_*(j)\in I_{1/4,\delta}$ it follows that 
$$
T_{k_j,\sigma_*(j)}\to 0 \text{ as } j\to\infty. 
$$

It remains to verify the amplitude statement. By
\eqref{eq:phi-uniform},
$$
    v^{j,\sigma_*(j)}(0)
    =
    \varphi_{j,\sigma_*(j)}(0)
    \longrightarrow
    Q^{\sigma_0}(0)>0 \text{ as }j\to\infty.
$$
Note that, by $\sigma_*(j)\in I_{1/4,\delta}$, $\frac{\sigma_0}{\sigma_*(j)}> (1/4)(1/4-1/8)=1/32$ for all $j\ge j_1$. 
Then, for all sufficiently large $j\ge j_1$, for the 
obtained $T_{k_j,\sigma_*(j)}$-periodic solution $x$ 
of equation \eqref{eq:main}, we have 
$$
|x(0)|=\left(\frac{\sigma_0}{\sigma_*(j) T_{k_j,\sigma_*(j)}}\right)^{1/\kappa}|v^{j,\sigma_*(j)}(0)|=\left(k_j+\sigma_*(j)\right)^{1/\kappa}
\left(\frac{\sigma_0}{\tau\sigma_*(j)}\right)^{1/\kappa}|v^{j,\sigma_*(j)}(0)| \to\infty
$$
as $j\to\infty$. 

This completes the proof.

\section{Discussion}

In this paper, we have proved that, for every choice of the parameters $a>0$, $\tau>0$, $\kappa>0$, the delay differential equation
\eqref{eq:main} has a sequence of nonconstant periodic solutions whose minimal periods tend to zero and whose amplitudes tend to infinity.

 In our previous work \cite{HK}, infinitely many periodic solutions were constructed for certain special values of the reaction delay $\tau$. The present result shows that this phenomenon is not restricted to such exceptional parameter values. Thus, arbitrarily rapid oscillations of arbitrarily large amplitude occur for every positive reaction delay, even when the feedback function is fixed and has the simple form $g(u)=u|u|^\kappa$. 

The proof also provides additional information about the mechanism responsible for the existence of these solutions. We establish that the Kaplan--Yorke type periodic solution of the auxiliary equation $x'(t)=-g(x(t-1))$ is hyperbolic and has exactly one Floquet multiplier outside the unit circle. This result may be of independent interest. Hyperbolicity allows us to continue the periodic orbit under small perturbations, while an arithmetic argument concerning the delays and a suitable adjustment of the period make it possible to obtain periodic solutions of the original equation. The combination of these ideas may also be applicable to other delay differential equations with homogeneous nonlinearities.

Several questions concerning the dynamics of equation \eqref{eq:main} remain open. 
First, the stability properties of the periodic solutions constructed in this paper deserve further investigation. Although the periodic orbits of the auxiliary equations used in the perturbation argument are hyperbolic and unstable, this does not immediately establish the hyperbolicity of the corresponding periodic orbits of \eqref{eq:main}. It would be interesting to determine whether these periodic orbits are hyperbolic and, if so, to describe their unstable dimensions and Floquet spectra.

A second problem concerns the global dynamics. The introduction of the reaction delay $\tau>0$ changes the behavior of the original price model substantially. In particular, even for $0<a<1$, when the zero solution of the model without reaction delay is globally asymptotically stable, equation \eqref{eq:main} possesses infinitely many nonconstant periodic solutions. This raises the question whether every forward solution of \eqref{eq:main} converges either to zero or to a periodic orbit, or whether more complicated asymptotic behavior is possible. 

Another interesting question concerns the critical parameter value $a=1$. Linearization at zero gives that 
 $\lambda=0$ is a simple zero of the characteristic function for $a\ne1$, and has algebraic multiplicity two for $a=1$. Thus, at $a=1$, the equilibrium exhibits a degeneracy reminiscent of a Bogdanov--Takens bifurcation. However, the zero characteristic root persists for all values of $a$, and the nonlinear term is not necessarily sufficiently smooth for the classical Bogdanov--Takens theory. A detailed center-manifold and bifurcation analysis near $a=1$, including the role of the reaction delay $\tau$ and the exponent $\kappa$, would therefore be of interest. See \cite{Walther-2} for the case $\tau=0$ and $\kappa=1$. 

Finally, it would be worthwhile to investigate to what extent the present results extend to more general feedback functions. The homogeneity of $g$ plays an essential role in the rescaling argument. It is natural to ask whether infinitely many rapidly oscillating periodic solutions can still be obtained for nonlinearities that are only asymptotically homogeneous, or under other suitable growth assumptions at infinity.
These problems indicate that, despite the simple form of equation \eqref{eq:main}, its global dynamics may be considerably more complicated than those of the original price model without reaction delay.

\end{document}